\documentclass[11pt,twoside]{article}
\usepackage{theorem}
\usepackage{epsfig,amsmath,amssymb}
\usepackage{color}
\allowdisplaybreaks[1]

\newtheorem{thm}{\bf Theorem}
\newtheorem{cor}[thm]{\bf Corollary}

\newtheorem{defn}{\bf Definition}
\newtheorem{rem}{\bf Remark}
\numberwithin{equation}{section}

\title{\bf On Transformation of Infinite Products, II:
           Expansions and Error Estimates}

\author{Soon-Mo Jung}

\date{\small\it Mathematics Section,
                College of Science and Technology,
                Hongik University,
                30016 Sejong, Republic of Korea \\
                email: smjung747@gmail.com}

\begin{document}
\maketitle


\begin{abstract}
We establish a necessary and sufficient condition for
expanding infinite products of finite or infinite sums of
complex numbers as absolutely summable families of infinite
products, assuming a nonzero reference product.
For nonnegative factors, we obtain a necessary and sufficient
condition for interchanging limits and infinite products.
These results weaken the assumptions of our 1996 paper.
We also derive explicit error estimates for finite
approximations.
\end{abstract}



\section{Introduction}
\label{sec:1}

We investigate extensions of the finite distributive law to
infinite products of sums.
For related infinite-product identities and analytic product
expansions, see \cite{1,2,3,6,13} and
\cite{4,5,7,8,9,10,11,12,14}, respectively; for recent
treatments and applications, see
\cite{bridges2024,little2022,serov2023}.
In Section \ref{sec:2}, we replace the rapid-convergence
assumptions of \cite{jung96} by a summability condition and
prove that, if
$\lim\limits_{m \to \infty} \prod\limits_{i=1}^m a_{i1}$
exists and is nonzero, this condition is necessary and
sufficient for the existence and absolute summability of the
expanded products.
We thereby treat finite and infinite inner sums in one theorem
and resolve the open problem posed in \cite{jung96} under the
hypotheses of Theorem \ref{thm:1}, even for complex factors.
In Section \ref{sec:3}, we establish a necessary and
sufficient condition for interchanging a limit and an infinite
product of nonnegative sums, weakening the corresponding
assumptions of \cite{jung96}.
Section \ref{sec:4} provides explicit error estimates for
finite approximations, and Section \ref{sec:5} gives an
application and concluding remarks.

For $m, n \in \mathbb{N}$, let
\begin{align*}
\begin{array}{ll}
J_n^m = \big\{ (j_i)_{i \in \{ 1, 2, \ldots, m \}} :
               j_i \in \{ 1, 2, \ldots, n \} \big\},
& J_\infty^m
  = \big\{ (j_i)_{i \in \{ 1, 2, \ldots, m \}} :
           j_i \in \mathbb{N} \big\},
\vspace*{2mm}\\
J_n = \big\{ (j_i)_{i \in \mathbb{N}} :
             j_i \in \{ 1, 2, \ldots, n \} \big\},
& J_\infty
  = \big\{ (j_i)_{i \in \mathbb{N}} : j_i \in \mathbb{N}
    \big\}.
\end{array}
\end{align*}
A family $\{ b_i \}_{i \in I}$ of complex numbers, indexed by
an arbitrary set $I$, is \emph{absolutely summable} if
\begin{align*}
\sup_{F \subset I,\; F\; \text{finite}} \sum_{i \in F} | b_i |
< \infty.
\end{align*}
In this case,
$\sum\limits_{i \in I} b_i
 = \lim\limits_{F \uparrow I} \sum\limits_{i \in F} b_i$,
where finite subsets are directed by inclusion.
Such a family has at most countably many nonzero terms.
Sums indexed by $J_n$ or $J_\infty$ are interpreted in this
sense.

For complex numbers $a_{ij}$, the finite distributive law
gives
\begin{align} \label{eq:1.1}
\prod_{i=1}^n \sum_{j=1}^m a_{ij}
= \sum_{(j_i) \in J_m^n} \prod_{i=1}^n a_{ij_i}
\end{align}
(see $(1.1)$ in \cite{jung96}).
If the $n$ inner series converge absolutely, passage to the
limit as $m \to \infty$ gives
\begin{align} \label{eq:1.1a}
\prod_{i=1}^n \sum_{j=1}^\infty a_{ij}
= \sum_{(j_i) \in J_\infty^n} \prod_{i=1}^n a_{ij_i}.
\end{align}
We seek conditions under which
\begin{align} \label{eq:1.2}
\prod_{i=1}^\infty \sum_{j=1}^n a_{ij}
= \sum_{(j_i) \in J_n} \prod_{i=1}^\infty a_{ij_i}
\end{align}
and
\begin{align} \label{eq:1.3}
\prod_{i=1}^\infty \sum_{j=1}^\infty a_{ij}
= \sum_{(j_i) \in J_\infty} \prod_{i=1}^\infty a_{ij_i}
\end{align}
are valid.


\begin{defn} \label{def:1}
An infinite product $\prod\limits_{i=1}^\infty a_i$ is called
\emph{convergent} if there exists $n \in \mathbb{N}$ such that
$\lim\limits_{N \to \infty} \prod\limits_{i=n}^N a_i$ exists
and is nonzero.
Otherwise, it is called \emph{divergent}.
\end{defn}

Whenever
$\lim\limits_{N \to \infty} \prod\limits_{i=1}^N a_i = 0$, we
write $\prod\limits_{i=1}^\infty a_i = 0$, regardless of
convergence in the sense of Definition \ref{def:1}.


\section{Expansion of infinite products of sums}
\label{sec:2}

Let $(a_{ij})$ be a double sequence of complex numbers
satisfying
\begin{align} \label{eq:2.1}
\prod_{i=1}^\infty a_{i1} = M \neq 0.
\end{align}
The following theorem treats finite and infinite inner sums
simultaneously.
The finite case follows by setting $a_{ij} = 0$ for $j > n$.


\begin{thm} \label{thm:1}\label{thm:3}\label{thm:4}
Let $(a_{ij})$ be a double sequence of complex numbers
satisfying $(\ref{eq:2.1})$.
The following conditions are equivalent:
\begin{itemize}
\item[$(i)$]  $\displaystyle
               \sum_{i=1}^\infty \sum_{j=2}^\infty
               \bigg| \frac{a_{ij}}{a_{i1}} \bigg| < \infty$.
\item[$(ii)$] For every $(j_i) \in J_\infty$, the partial
              products $\prod\limits_{i=1}^m a_{ij_i}$ have a
              finite complex limit as $m \to \infty$, and the
              family of these limits is absolutely summable.
\end{itemize}
If these conditions hold, then $(\ref{eq:1.2})$ holds for
every $n \in \mathbb{N}$, and
\begin{align} \label{eq:20261212d}
\lim_{n \to \infty} \sum_{(j_i) \in J_n}
\prod_{i=1}^\infty a_{ij_i}
= \sum_{(j_i) \in J_\infty} \prod_{i=1}^\infty a_{ij_i}
= \prod_{i=1}^\infty \sum_{j=1}^\infty a_{ij}.
\end{align}
Moreover,
\begin{align*}
\sum_{(j_i) \in J_\infty}
\Bigg| \prod_{i=1}^\infty a_{ij_i} \Bigg|
= | M | \prod_{i=1}^\infty
  \Bigg(
  1 + \sum_{j=2}^\infty \bigg| \frac{a_{ij}}{a_{i1}} \bigg|
  \Bigg)
< \infty.
\end{align*}
\end{thm}

\noindent
\emph{Proof}.
Assume $(i)$ and put
$S = \big\{ i \in \mathbb{N} : j_i \neq 1 \big\}$ for every
$(j_i) \in J_\infty$.
By $(i)$, there exists an $N \in \mathbb{N}$ such that
\begin{align*}
\sum_{j=2}^\infty \bigg| \frac{a_{ij}}{a_{i1}} \bigg|
\leq \frac{1}{2}
\end{align*}
for all $i \geq N$.
By (\ref{eq:2.1}), there is $C > 0$ such that
$\Big| \prod\limits_{i=1}^m a_{i1} \Big| \leq C$ for every
$m \in \mathbb{N}$.
Using the identity
\begin{align} \label{eq:20261212a}
\prod_{i=1}^m a_{ij_i}
= \Bigg( \prod_{i=1}^m a_{i1} \Bigg)
  \prod_{\substack{i \in S \\ i \leq m}}
  \frac{a_{ij_i}}{a_{i1}}
\end{align}
for each $m \in \mathbb{N}$, we obtain, if $S$ is finite,
\begin{align} \label{eq:20261212f}
\prod_{i=1}^\infty a_{ij_i}
= M \prod_{i \in S} \frac{a_{ij_i}}{a_{i1}}.
\end{align}
If $S$ is infinite, then it follows from (\ref{eq:20261212a})
that for $m \geq N$,
\begin{align} \label{eq:4.5}
\begin{split}
\Bigg| \prod_{i=1}^m a_{ij_i} \Bigg|
\leq C \prod_{\substack{i \in S \\ i < N}}
     \bigg| \frac{a_{ij_i}}{a_{i1}} \bigg|
     \bigg( \frac{1}{2}
     \bigg)^{\# \{ i \in S\, : N \leq i \leq m \}} 
\to  0 ~~~ \mbox{as}~ m \to \infty.
\end{split}
\end{align}

Thus all sequences
$\Big( \prod\limits_{i=1}^m a_{ij_i} \Big)_{m\in\mathbb{N}}$,
for $(j_i) \in J_\infty$, have finite limits, and only
sequences with finite $S$ can contribute nonzero terms.

For each fixed $m$, restrict $(j_i) \in J_\infty$ to sequences
with $j_i = 1$ for all $i > m$.
Then $S \subset \{ 1, 2, \ldots, m \}$, so the formula for
finite $S$ gives
\begin{align*}
\prod_{i=1}^\infty a_{ij_i}
= M \prod_{i=1}^m \frac{a_{ij_i}}{a_{i1}}.
\end{align*}
Each series
$\sum\limits_{j=1}^\infty \big| \frac{a_{ij}}{a_{i1}} \big|$
converges due to $(i)$.
Each $(j_i) \in J_\infty^m$ extends uniquely to a sequence in
$J_\infty$ by putting $j_i = 1$ for $i > m$.
Taking absolute values in the preceding product formula gives
\begin{align*}
\Bigg| \prod_{i=1}^\infty a_{ij_i} \Bigg|
= | M | \prod_{i=1}^m \bigg| \frac{a_{ij_i}}{a_{i1}} \bigg|.
\end{align*}
By the above one-to-one correspondence, the first equality
below follows.
By (\ref{eq:1.1a}) and $(i)$, we obtain
\begin{align} \label{eq:20261212b}
\begin{split}
\sum_{\substack{(j_i) \in J_\infty \\ j_i = 1\; (i > m)}}
\Bigg| \prod_{i=1}^\infty a_{ij_i} \Bigg|
& =    | M | \sum_{(j_i) \in J_\infty^m}
       \prod_{i=1}^m \bigg| \frac{a_{ij_i}}{a_{i1}} \bigg|
  =    | M | \prod_{i=1}^m \sum_{j=1}^\infty
       \bigg| \frac{a_{ij}}{a_{i1}} \bigg| \\
& \leq | M | \exp \Bigg( \sum_{i=1}^m \sum_{j=2}^\infty
       \bigg| \frac{a_{ij}}{a_{i1}} \bigg| \Bigg)
  \leq | M | \exp \Bigg( \sum_{i=1}^\infty \sum_{j=2}^\infty
       \bigg| \frac{a_{ij}}{a_{i1}} \bigg| \Bigg) \\
& <    \infty,
\end{split}
\end{align}
where we used
$\sum\limits_{j=1}^\infty \big| \frac{a_{ij}}{a_{i1}} \big|
 = 1 + \sum\limits_{j=2}^\infty
   \big| \frac{a_{ij}}{a_{i1}} \big|$ and
$1 + t \leq e^t$ for all $t \geq 0$.
As $m \to \infty$, the index sets
$\{ (j_i) \in J_\infty : j_i = 1 ~\mbox{for~all}~ i > m \}$
increase to the set of all sequences with finite $S$.
Hence, (\ref{eq:4.5}) and (\ref{eq:20261212b}) give
\begin{align*}
\sum_{(j_i) \in J_\infty}
\Bigg| \prod_{i=1}^\infty a_{ij_i} \Bigg|
= | M | \prod_{i=1}^\infty
  \Bigg(
  1 + \sum_{j=2}^\infty \bigg| \frac{a_{ij}}{a_{i1}} \bigg|
  \Bigg)
< \infty.
\end{align*}
This proves $(ii)$ and the asserted absolute sum formula.

Without absolute values, the same distributive law gives
\begin{align*}
\sum_{\substack{(j_i) \in J_\infty \\ j_i = 1\, (i > m)}}
\prod_{i=1}^\infty a_{ij_i}
= M \prod_{i=1}^m
  \Bigg( 1 + \sum_{j=2}^\infty \frac{a_{ij}}{a_{i1}} \Bigg)
= \frac{M}{\prod\limits_{i=1}^m a_{i1}}
  \prod_{i=1}^m \sum_{j=1}^\infty a_{ij}.
\end{align*}

Multiplying the preceding equality by
$\frac{1}{M} \prod\limits_{i=1}^m a_{i1}$ gives
\begin{align*}
\prod_{i=1}^m \sum_{j=1}^\infty a_{ij}
= \bigg( \frac{1}{M} \prod_{i=1}^m a_{i1} \bigg)
  \sum_{\substack{(j_i) \in J_\infty \\ j_i = 1\; (i > m)}}
  \prod_{i=1}^\infty a_{ij_i}.
\end{align*}
By (\ref{eq:4.5}), all sequences with infinite $S$ contribute
zero, while every sequence with finite $S$ satisfies $j_i = 1$
for all $i > m$ whenever $m$ is sufficiently large.
Hence absolute summability yields
\begin{align*}
\lim_{m\to\infty}
\sum_{\substack{(j_i) \in J_\infty \\ j_i = 1\; (i > m)}}
\prod_{i=1}^\infty a_{ij_i}
= \sum_{(j_i) \in J_\infty} \prod_{i=1}^\infty a_{ij_i}.
\end{align*}
Since
$\lim\limits_{m \to \infty}
 \frac{1}{M} \prod\limits_{i=1}^m a_{i1} = 1$
by (\ref{eq:2.1}), the preceding two equalities give
\begin{align} \label{eq:20261212e}
\prod_{i=1}^\infty \sum_{j=1}^\infty a_{ij}
= \lim_{m \to \infty} \prod_{i=1}^m \sum_{j=1}^\infty a_{ij}
= \sum_{(j_i) \in J_\infty} \prod_{i=1}^\infty a_{ij_i}.
\end{align}

For each fixed $n \in \mathbb{N}$, (\ref{eq:1.1}) and the
product formula (\ref{eq:20261212f}) for finite $S$ give
\begin{align*}
\sum_{\substack{(j_i) \in J_n \\ j_i = 1\; (i > m)}}
\prod_{i=1}^\infty a_{ij_i}
= M \sum_{(j_i) \in J_n^m}
  \prod_{i=1}^m \frac{a_{ij_i}}{a_{i1}}
= \frac{M}{\prod\limits_{i=1}^m a_{i1}}
  \prod_{i=1}^m \sum_{j=1}^n a_{ij}.
\end{align*}
Multiplying by $\frac{1}{M} \prod\limits_{i=1}^m a_{i1}$ and
letting $m \to \infty$, we obtain, by absolute summability,
(\ref{eq:4.5}), and (\ref{eq:2.1}),
\begin{align*}
\prod_{i=1}^\infty \sum_{j=1}^n a_{ij}
= \lim_{m \to \infty} \prod_{i=1}^m \sum_{j=1}^n a_{ij}
= \sum_{(j_i) \in J_n} \prod_{i=1}^\infty a_{ij_i},
\end{align*}
which proves (\ref{eq:1.2}).
If $S$ is finite, then $(j_i) \in J_n$ for every
$n \geq \max (\{ 1 \} \cup \{ j_i : i \in S \})$.
Since $J_n \subset J_{n+1}$ and all terms with infinite $S$
are zero by (\ref{eq:4.5}), absolute summability gives
\begin{align*}
\lim_{n \to \infty}
\sum_{(j_i) \in J_n} \prod_{i=1}^\infty a_{ij_i}
= \sum_{(j_i) \in J_\infty} \prod_{i=1}^\infty a_{ij_i},
\end{align*}
which together with (\ref{eq:20261212e}) proves
(\ref{eq:20261212d}).

Conversely, assume $(ii)$.
For each $r \in \mathbb{N}$ and $s \geq 2$, choose $j_r = s$
and $j_i = 1$ for $i \neq r$.
By (\ref{eq:2.1}), the corresponding product is
$M \frac{a_{rs}}{a_{r1}}$.
These sequences are distinct, so
\begin{align*}
| M | \sum_{r=1}^\infty \sum_{s=2}^\infty
\bigg| \frac{a_{rs}}{a_{r1}} \bigg|
\leq \sum_{(j_i) \in J_\infty}
     \Bigg| \prod_{i=1}^\infty a_{ij_i} \Bigg|
<    \infty.
\end{align*}
Since $M \neq 0$, $(i)$ follows.
\hfill$\Box$


\begin{rem} \label{rem:2.1}
Condition $(i)$ of Theorem \ref{thm:1} allows the absolute
values of the ratios $\frac{a_{ij}}{a_{i1}}$ to tend to zero
as slowly as $\frac{1}{i^2}$.
For example, take $n = 2$,
$a_{i1} = \exp \Big( \frac{(-1)^i}{i} \Big)$, and
$a_{i2} = \frac{1}{i^2}$, and $a_{ij} = 0$ for $j > 2$.
Then we have
\begin{align*}
\prod_{i=1}^\infty a_{i1}
= \exp \Bigg( \sum_{i=1}^\infty \frac{(-1)^i}{i} \Bigg)
= \frac{1}{2} ~~~\mbox{and}~~~
\sum_{i=1}^\infty \bigg| \frac{a_{i2}}{a_{i1}} \bigg|
\leq e \sum_{i=1}^\infty \frac{1}{i^2}
<    \infty.
\end{align*}
However, by $e^t \geq 1 + t$ for $t \geq 0$, we obtain
\begin{align*}
\sum_{i=1}^\infty \Bigg| \sum_{j=1}^2 | a_{ij} | - 1 \Bigg|
\geq \sum_{k=1}^\infty
     \bigg( e^{1/(2k)} + \frac{1}{(2k)^2} - 1 \bigg)
\geq \sum_{k=1}^\infty \frac{1}{2k}
=    \infty.
\end{align*}
Thus the corresponding condition $(2.3)$ in \cite{jung96} is
not necessary.
\end{rem}


\section{Interchange of limits and infinite products}
\label{sec:3}

We establish a necessary and sufficient condition for
interchanging a limit and an infinite product.
Let $(a_{ij})$ be a nonnegative double sequence satisfying
\begin{align} \label{eq:3.1}
\sum_{j=1}^\infty a_{ij} < \infty
~~~ (\mbox{for}~ i \in \mathbb{N}),
\end{align}
\vspace*{-5mm}
\begin{align} \label{eq:3.2}
0 \leq \lim_{N \to \infty}
\prod_{i=1}^N \sum_{j=1}^\infty a_{ij} < \infty,
\end{align}
\vspace*{-5mm}
\begin{align} \label{eq:3.3}
\prod_{i=1}^\infty \sum_{j=1}^\infty a_{ij} > 0
\implies
\lim_{n \to \infty} \sum_{i=1}^\infty
\frac{\sum\limits_{j=n+1}^\infty a_{ij}}
     {\sum\limits_{j=1}^\infty a_{ij}}
= 0.
\end{align}
In (\ref{eq:3.3}), the product is assumed positive, so every
row sum is positive.
The sum of the nonnegative quotients may be infinite for some
$n$, but the limit condition requires it to be finite for all
sufficiently large $n$ and to tend to zero.

Conditions $(3.1)$--$(3.3)$ in \cite{jung96} require $r_i > 1$,
$\alpha > 0$, and $s_n \to \infty$ such that
\begin{align*}
\sum_{j=1}^\infty a_{ij} \leq r_i, ~~~
\prod_{j=1}^\infty r_j < \infty, ~~~
\sum_{j=n+1}^\infty a_{ij} \leq \frac{1}{s_n^{\alpha i}}
\end{align*}
for every $i$ and all sufficiently large $n$.
The first two bounds imply (\ref{eq:3.1}) and (\ref{eq:3.2}),
since
\begin{align*}
\prod_{i=1}^N \sum_{j=1}^\infty a_{ij}
= \Bigg( \prod_{i=1}^N r_i \Bigg)
  \prod_{i=1}^N
  \Bigg( \frac{1}{r_i} \sum_{j=1}^\infty a_{ij} \Bigg),
\end{align*}
where the second product is non-increasing in $N$.
If the limit in (\ref{eq:3.2}) is positive, the row sums tend
to $1$ (as ratios of consecutive partial products).
Hence
\begin{align*}
\sum_{i=1}^\infty
\frac{\sum\limits_{j=n+1}^\infty a_{ij}}
     {\sum\limits_{j=1}^\infty a_{ij}}
\leq \frac{1}
          {\inf\limits_{i \in \mathbb{N}}
           \sum\limits_{j=1}^\infty a_{ij}}
     \cdot \frac{1}{s_n^\alpha - 1}
\end{align*}
for sufficiently large $n$, by the geometric series formula.
If the limit is zero, (\ref{eq:3.3}) holds.

The converse fails.
Let $a_{i1} = 1$ and $a_{ij} = \frac{1}{2^i j(j-1)}$ for
$j \geq 2$.
Then
\begin{align*}
\sum_{j=1}^\infty a_{ij} = 1 + \frac{1}{2^i} ~~~\mbox{and}~~~
\sum_{j=n+1}^\infty a_{ij} = \frac{1}{2^i n},
\end{align*}
so (\ref{eq:3.1})--(\ref{eq:3.3}) hold, since the partial
products of $1 + \frac{1}{2^i}$ increase and are bounded by
$e$ (by $1 + t \leq e^t$), and the sum in (\ref{eq:3.3}) is at
most $\frac{1}{n}$.
However, $\frac{1}{2^i n} \leq \frac{1}{s_n^{\alpha i}}$
cannot hold for every $i$ once $s_n^\alpha > 2$.


\begin{thm} $($cf.~{\rm \cite[{\rm Theorem~2}]{14}}$)$
\label{thm:2}
Let $(a_{ij})$ be a nonnegative double sequence satisfying
conditions $(\ref{eq:3.1})$ and $(\ref{eq:3.2})$.
Then, for every $n \in \mathbb{N}$, the partial products
$\prod\limits_{i=1}^N \sum\limits_{j=1}^n a_{ij}$ have a
finite nonnegative limit as $N \to \infty$.
Moreover,
\begin{align*}
\lim_{n \to \infty} \prod_{i=1}^\infty \sum_{j=1}^n a_{ij}
= \prod_{i=1}^\infty \sum_{j=1}^\infty a_{ij}
\end{align*}
if and only if condition $(\ref{eq:3.3})$ holds.
\end{thm}

\noindent
\emph{Proof}.
$(a)$ Put
\begin{align*}
P = \prod_{i=1}^\infty \sum_{j=1}^\infty a_{ij}.
\end{align*}
If $P = 0$, then we have
\begin{align*}
0 \leq \prod_{i=1}^N \sum_{j=1}^n a_{ij}
  \leq \prod_{i=1}^N \sum_{j=1}^\infty a_{ij} 
  \to  P = 0 ~~~ \mbox{as}~ N \to \infty
\end{align*}
for every $n \in \mathbb{N}$.
Thus
$\prod\limits_{i=1}^\infty \sum\limits_{j=1}^n a_{ij} = 0$ for
every $n \in \mathbb{N}$ by the squeeze theorem.
Hence the asserted equality holds, and condition
(\ref{eq:3.3}) is automatically satisfied.

$(b)$ Suppose now that $0 < P < \infty$.
In this case all the row sums are positive.
For $i, n \in \mathbb{N}$, we have
\begin{align*}
0 \leq \frac{\sum\limits_{j=n+1}^\infty a_{ij}}
            {\sum\limits_{j=1}^\infty a_{ij}}
  \leq 1.
\end{align*}
For every $N, n \in \mathbb{N}$, we obtain
\begin{align*}
\prod_{i=1}^N \sum_{j=1}^n a_{ij}
= \Bigg( \prod_{i=1}^N \sum_{j=1}^\infty a_{ij} \Bigg)
  \prod_{i=1}^N
  \left( 1 - \frac{\sum\limits_{j=n+1}^\infty a_{ij}}
                  {\sum\limits_{j=1}^\infty a_{ij}}
  \right).
\end{align*}
The last product is non-increasing in $N$ and bounded below by
zero.
Letting $N \to \infty$ therefore gives
\begin{align} \label{eq:3.4}
\prod_{i=1}^\infty \sum_{j=1}^n a_{ij}
= P \prod_{i=1}^\infty
    \left( 1 - \frac{\sum\limits_{j=n+1}^\infty a_{ij}}
                    {\sum\limits_{j=1}^\infty a_{ij}}
    \right).
\end{align}

If (\ref{eq:3.3}) holds, then we have
\begin{align*}
1 - \prod_{i=1}^N (1 - t_i)
=    \sum_{i=1}^N
     \Bigg(
     \prod_{k=1}^{i-1} (1 - t_k) - \prod_{k=1}^i (1 - t_k)
     \Bigg)
=    \sum_{i=1}^N t_i \prod_{k=1}^{i-1} (1 - t_k)
\leq \sum_{i=1}^N t_i
\end{align*}
for $0 \leq t_i \leq 1$.
Letting $N \to \infty$, we obtain
\begin{align*}
0 \leq 1 - \prod_{i=1}^\infty (1 - t_i)
  \leq \sum_{i=1}^\infty t_i.
\end{align*}
Consequently, by (\ref{eq:3.3}) and (\ref{eq:3.4}),
\begin{align*}
0 & \leq P - \prod_{i=1}^\infty \sum_{j=1}^n a_{ij}
    =    P \left( 1 - \prod_{i=1}^\infty
           \left(1 - \frac{\sum\limits_{j=n+1}^\infty a_{ij}}
                          {\sum\limits_{j=1}^\infty a_{ij}}
           \right)
           \right)
    \leq P \sum_{i=1}^\infty
         \frac{\sum\limits_{j=n+1}^\infty a_{ij}}
              {\sum\limits_{j=1}^\infty a_{ij}} \\
  & \to  0 ~~~ \mbox{as}~ n \to \infty.
\end{align*}

Conversely, suppose that
\begin{align*}
\lim_{n \to \infty} \prod_{i=1}^\infty \sum_{j=1}^n a_{ij}
= \prod_{i=1}^\infty \sum_{j=1}^\infty a_{ij}
= P
> 0.
\end{align*}
By the preceding factorization (\ref{eq:3.4}), we have
\begin{align*}
\lim_{n \to \infty} \prod_{i=1}^\infty
\left( 1 - \frac{\sum\limits_{j=n+1}^\infty a_{ij}}
                {\sum\limits_{j=1}^\infty a_{ij}}
\right)
= \lim_{n \to \infty} \frac{1}{P}
  \prod_{i=1}^\infty \sum_{j=1}^n a_{ij}
= 1.
\end{align*}
Hence this infinite product is positive for all sufficiently
large $n$.
For such $n$, every factor is positive.
Since
\begin{align*}
-\ln (1-t) = \int_0^t \frac{ds}{1-s} \geq t ~~~
(\mbox{for}~ 0 \leq t < 1),
\end{align*}
applying this inequality to the first $N$ factors and letting
$N \to \infty$ gives
\begin{align*}
0 & \leq \sum_{i=1}^\infty
         \frac{\sum\limits_{j=n+1}^\infty a_{ij}}
              {\sum\limits_{j=1}^\infty a_{ij}}
    \leq -\ln
         \prod_{i=1}^\infty
         \left( 1 - \frac{\sum\limits_{j=n+1}^\infty a_{ij}}
                         {\sum\limits_{j=1}^\infty a_{ij}}
         \right)
    =    -\ln
         \left(
         \frac{1}{P}
         \prod\limits_{i=1}^\infty \sum\limits_{j=1}^n a_{ij}
         \right) \\
  & \to  0 ~~~ \mbox{as}~ n \to \infty.
\end{align*}
This proves condition (\ref{eq:3.3}) and completes the proof.
\hfill$\Box$


\section{Error estimates}
\label{sec:4}

Theorem \ref{thm:1} gives an exact expansion of an infinite
product.
We now estimate the error of finite approximations.
Let $(a_{ij})$ be a nonnegative double sequence satisfying
\begin{align} \label{eq:4.1}
\prod_{i=1}^\infty a_{i1} = M > 0
\end{align}
and
\begin{align} \label{eq:4.2}
\sum_{i=1}^\infty \sum_{j=2}^\infty \frac{a_{ij}}{a_{i1}}
= U < \infty.
\end{align}
Put
\begin{align*}
P = \prod_{i=1}^\infty \sum_{j=1}^\infty a_{ij}.
\end{align*}
By Theorem \ref{thm:1} and $1 + t \leq e^t$ for $t \geq 0$,
\begin{align} \label{eq:4.7}
0 <    M
  \leq P
  =    M \prod_{i=1}^\infty
       \Bigg( 1 + \sum_{j=2}^\infty \frac{a_{ij}}{a_{i1}}
       \Bigg)
  \leq M e^U < \infty.
\end{align}

For $m, n \in \mathbb{N}$, define
\begin{align*}
P_{m,n}
= M \prod_{i=1}^m
  \Bigg( 1 + \sum_{j=2}^n \frac{a_{ij}}{a_{i1}} \Bigg)
= M \sum_{(j_1, j_2, \ldots, j_m) \in J_n^m}
  \prod_{i=1}^m \frac{a_{ij_i}}{a_{i1}},
\end{align*}
where the second equality follows from (\ref{eq:1.1}), and
\begin{align*}
E_{m,n}
= \sum_{i=1}^m \sum_{j=n+1}^\infty \frac{a_{ij}}{a_{i1}} +
  \sum_{i=m+1}^\infty \sum_{j=2}^\infty \frac{a_{ij}}{a_{i1}}.
\end{align*}
In $P_{m,n}$, the factors with $i \leq m$ are
$\sum\limits_{j=1}^n a_{ij}$, whereas those with $i > m$ are
$a_{i1}$; more precisely,
\begin{align*}
P_{m,n}
= \Bigg( \prod_{i=m+1}^\infty a_{i1} \Bigg)
  \Bigg( \prod_{i=1}^m \sum_{j=1}^n a_{ij} \Bigg).
\end{align*}


\begin{thm} \label{thm:5.1}
Let $(a_{ij})$ be a nonnegative double sequence satisfying
conditions $(\ref{eq:4.1})$ and $(\ref{eq:4.2})$.
Then
\begin{align} \label{eq:5.1}
\begin{split}
& \Bigg| \prod_{i=1}^\infty \sum_{j=1}^\infty a_{ij} -
         \Bigg( \prod_{i=m+1}^\infty a_{i1} \Bigg)
         \Bigg( \prod_{i=1}^m \sum_{j=1}^n a_{ij} \Bigg)
  \Bigg| \\
& \hspace*{3mm}
  \leq \bigg( 1 - \frac{1}{e^{E_{m,n}}} \bigg)
       \prod_{i=1}^\infty \sum_{j=1}^\infty a_{ij}
  \leq P E_{m,n} \\
& \hspace*{3mm}
  \leq M e^U E_{m,n}
\end{split}
\end{align}
for all $m, n \in \mathbb{N}$.
\end{thm}

\noindent
\emph{Proof}.
For $0 \leq v \leq u$, we have
\begin{align*}
0 \leq \ln (1 + u) - \ln (1 + v)
  =    \int_v^u \frac{dt}{1 + t}
  \leq u - v.
\end{align*}
By the definitions of $P$ and $P_{m,n}$ and this inequality,
\begin{align*}
0 & \leq \ln \frac{P}{P_{m,n}} \\
  & =    \sum_{i=1}^m
         \Bigg[
         \ln \Bigg( 
             1 + \sum_{j=2}^\infty \frac{a_{ij}}{a_{i1}}
             \Bigg) -
         \ln \Bigg( 
             1 + \sum_{j=2}^n \frac{a_{ij}}{a_{i1}} 
             \Bigg)
         \Bigg] +
         \sum_{i=m+1}^\infty
         \ln \Bigg( 
             1 + \sum_{j=2}^\infty \frac{a_{ij}}{a_{i1}}
             \Bigg) \\
  & \leq \sum_{i=1}^m 
         \sum_{j=n+1}^\infty \frac{a_{ij}}{a_{i1}} +
         \sum_{i=m+1}^\infty \sum_{j=2}^\infty
         \frac{a_{ij}}{a_{i1}} \\
  & =    E_{m,n}.
\end{align*}
Thus $P_{m,n} \geq \frac{P}{e^{E_{m,n}}}$, and
\begin{align*}
0 \leq P - P_{m,n}
  \leq P \bigg( 1 - \frac{1}{e^{E_{m,n}}} \bigg)
  \leq P E_{m,n}
  \leq M e^U E_{m,n},
\end{align*}
where $1 - \frac{1}{e^t} \leq t$ for $t \geq 0$; the last
inequality follows from $P \leq M e^U$ in (\ref{eq:4.7}).
\hfill$\Box$
\vspace*{5mm}

Letting $n \to \infty$ for fixed $m$ or $m \to \infty$ for
fixed $n$ in (\ref{eq:5.1}) gives the corresponding bounds,
with $E_{m,n}$ replaced, respectively, by
\begin{align*}
\sum_{i=m+1}^\infty \sum_{j=2}^\infty \frac{a_{ij}}{a_{i1}}
~~~\mbox{or}~~~
\sum_{i=1}^\infty \sum_{j=n+1}^\infty \frac{a_{ij}}{a_{i1}}.
\end{align*}
These limits follow from (\ref{eq:4.1}), (\ref{eq:4.2}) and
Theorem \ref{thm:1} applied to the finite inner sums.


\begin{cor} \label{cor:5.3}
Let $(a_{ij})$ be a nonnegative double sequence satisfying
conditions $(\ref{eq:4.1})$ and $(\ref{eq:4.2})$.
Then
\begin{align} \label{eq:5.4}
\begin{split}
& \Bigg| \prod_{i=1}^\infty \sum_{j=1}^\infty a_{ij} -
         \prod_{i=1}^m \sum_{j=1}^n a_{ij}
  \Bigg| \\
& \hspace*{3mm}
  \leq \Bigg(
       E_{m,n} +
       \Bigg| 1 - \prod_{i=m+1}^\infty \frac{1}{a_{i1}}
       \Bigg|
       \Bigg)
       \prod_{i=1}^\infty \sum_{j=1}^\infty a_{ij} \\
& \hspace*{3mm}
  \leq M e^U
       \Bigg(
       E_{m,n} +
       \Bigg|
       1 - \prod_{i=m+1}^\infty \frac{1}{a_{i1}}
       \Bigg|
       \Bigg)
\end{split}
\end{align}
for all $m, n \in \mathbb{N}$.
In particular,
\begin{align*}
\prod_{i=1}^m \sum_{j=1}^n a_{ij}
\to \prod_{i=1}^\infty \sum_{j=1}^\infty a_{ij}
\end{align*}
as $m, n \to \infty$.
\end{cor}

\noindent
\emph{Proof}.
Define
\begin{align*}
P'_{m,n} = \prod_{i=1}^m \sum_{j=1}^n a_{ij}
\end{align*}
for $m, n \in \mathbb{N}$.
By the definition of $P_{m,n}$, we have
\begin{align*}
P_{m,n} = P'_{m,n} \prod_{i=m+1}^\infty a_{i1}.
\end{align*}
Since $0 < P_{m,n} \leq P$, Theorem \ref{thm:5.1} gives
\begin{align} \label{eq:20261215a}
\begin{split}
| P - P'_{m,n} |
& \leq | P - P_{m,n} | + | P_{m,n} - P'_{m,n} | \\
& \leq P E_{m,n} +
       P_{m,n}
       \Bigg| 1 - \prod_{i=m+1}^\infty \frac{1}{a_{i1}} \Bigg|
       \\
& \leq P \Bigg(
         E_{m,n} +
         \Bigg| 1 - \prod_{i=m+1}^\infty \frac{1}{a_{i1}}
         \Bigg|
         \Bigg),
\end{split}
\end{align}
which proves (\ref{eq:5.4}) since $P \leq M e^U$ by
(\ref{eq:4.7}).
Moreover, (\ref{eq:4.1}) and (\ref{eq:4.2}) imply
\begin{align*}
\prod_{i=m+1}^\infty a_{i1} \to 1 ~~~\mbox{and}~~~
E_{m,n} \to 0 ~~~ \mbox{as}~ m, n \to \infty.
\end{align*}
Hence, it follows from (\ref{eq:20261215a}) that
$P'_{m,n} \to P$ as $m, n \to \infty$.
\hfill$\Box$


\section{Applications and concluding remarks}
\label{sec:5}

For $c_i \geq 0$, $\sum\limits_{i=1}^\infty c_i < \infty$, and
$z \geq 0$, Theorem \ref{thm:4}, with $a_{i1} = 1$,
$a_{i2} = c_i z$, and $a_{ij} = 0$ for all $i \geq 1$ and
$j \geq 3$, gives
\begin{align*}
\prod_{i=1}^\infty (1 + c_i z)
= 1 + \sum_{k=1}^\infty z^k
  \sum_{1 \leq i_1 < i_2 < \cdots < i_k}
  c_{i_1} c_{i_2} \cdots c_{i_k}.
\end{align*}
Corollary \ref{cor:5.3} bounds the error of finite
approximations.
For related generating functions in partition theory, see
\cite{bridges2024}.

In conclusion, the present results improve upon \cite{jung96}
in three respects: they replace its rapid-convergence
assumptions by weaker summability conditions, give necessary
and sufficient criteria for absolute summability of the
expanded products, and resolve the open problem posed at the
end of \cite{jung96} by identifying the limit of the
expansions of products of finite sums with the sum indexed by
$J_\infty$ under the hypotheses of Theorem \ref{thm:4}.
The error estimates in Section \ref{sec:4} additionally
quantify the accuracy of finite approximations.

The assumption $\prod\limits_{i=1}^\infty a_{i1} \neq 0$ in
Theorem \ref{thm:1} cannot in general be replaced by
$\prod\limits_{i=1}^\infty a_{i1} = 0$, even when every
$a_{i1}$ is nonzero.
When this product is zero, the identity may fail:
if $a_{i1} = a_{i2} = \frac{1}{2}$ and $a_{ij} = 0$ for all
$i \geq 1$ and $j \geq 3$, then
\begin{align*}
\prod_{i=1}^\infty \sum_{j=1}^\infty a_{ij} = 1
~~~\mbox{but}~~~
\prod_{i=1}^\infty a_{ij_i} = 0
\end{align*}
for every $(j_i) \in J_\infty$.
Thus condition $(ii)$ of Theorem \ref{thm:1} holds, whereas
condition $(i)$ fails, since
\begin{align*}
\sum_{i=1}^\infty \sum_{j=2}^\infty
\bigg| \frac{a_{ij}}{a_{i1}} \bigg|
= \sum_{i=1}^\infty 1
= \infty.
\end{align*}
Hence,
\begin{align*}
\prod_{i=1}^\infty \sum_{j=1}^\infty a_{ij}
=    1
\neq 0
=    \sum_{(j_i) \in J_\infty} \prod_{i=1}^\infty a_{ij_i},
\end{align*}
so (\ref{eq:1.3}) fails.
Thus finding conditions for valid expansions when
$\prod\limits_{i=1}^\infty a_{i1} = 0$ remains a problem for
further study.

\end{document}